\documentclass[11pt]{amsart}
\usepackage{amsmath,amsthm, amscd, amssymb, amsfonts}
\usepackage[]{xcolor} 

\usepackage{graphicx} % Required for inserting images

\usepackage{mathrsfs} 
\usepackage{figsize}

\usepackage[ruled,vlined]{algorithm2e}
\usepackage{algorithmicx}

\usepackage{float} %force image position

\usepackage{tikz} 

\usepackage{tkz-berge} 
\usepackage{tkz-graph}
\usetikzlibrary{arrows}
\usetikzlibrary{calc}
\usetikzlibrary{matrix}
\usetikzlibrary{decorations.pathreplacing}  

\usetikzlibrary{arrows.meta}

\usepgflibrary{shapes.geometric} 
\usetikzlibrary[topaths]
\usetikzlibrary{positioning}
\usetikzlibrary{arrows}

\usepackage{tabularx}

\usepackage[american,british]{babel}

\theoremstyle{plain}
\newtheorem{theorem}{Theorem}[section]
\newtheorem{corollary}[theorem]{Corollary}
\newtheorem{proposition}[theorem]{Proposition}
\newtheorem{lemma}[theorem]{Lemma}
\newtheorem{definition}[theorem]{Definition} 
 
\newtheorem{remark}[theorem]{Remark}
\newtheorem{example}[theorem]{Example}

\usepackage[colorlinks, bookmarks=false]{hyperref}

\def\F{\mathbb{F}} 

\def\C{{\mathbb C}}

\def\ch{\mathrm{char}}

\def\ad{\mathrm{ad}}

\newcommand{\graphE}{\mathscr{E}}
\newcommand{\UgraphE}{\underline{\mathscr{E}}}

\title[Engel Graphs of finite-dimensional Lie Algebras]{Engel Graphs of finite-dimensional Lie Algebras}

\author{Ismael Gutierrez}
 \address{Universidad del Norte,  Departamento de Matemáticas y Física y Ciencia de datos, Km 5 vía a Puerto Colombia, Barranquilla, Colombia.}
  \email{isgutier@uninorte.edu.co
}

 \author{Ana Meza}
\address{Universidad del Norte,  Departamento de Matemáticas y Física y Ciencia de Datos, Km 5 vía a Puerto Colombia, Barranquilla, Colombia.}
   \email{mezaana@uninorte.edu.co}

\author{David Towers}

 \address{Lancaster University, School of Mathematical Sciences, Lancaster LA1 4YF, United Kingdom.}
  \email{d.towers@lancaster.ac.uk
 }


\begin{document}

\begin{abstract}
We study three graphs associated with a finite-dimensional Lie algebra $L$ on the set $L^*$ of its nonzero elements: the Engel digraph, in which $x\to y$ whenever $(\ad x)^n(y)=0$ for some $n$; its strictly Engel refinement; and the co-Engel graph, the complement of the underlying Engel graph. The out-neighbourhood of $x$ in the Engel digraph is its Engel subalgebra, and the universal vertices include the ad-nilpotent elements; we show that there are no others over algebraically closed fields and for completely solvable algebras. Over a finite field, the Engel graph is connected with diameter at most two. We compute the three graphs for all Lie algebras of dimension at most three over $\F_q$, $q$ odd, and show that the Engel and co-Engel graphs do not distinguish $\mathfrak{sl}_2(\F_q)$ from certain solvable algebras, whereas the strictly Engel digraph does. We characterize the Lie algebras whose Engel graph is a tree, determining them completely in the solvable and in the restricted case, and classify the solvable Lie algebras with a planar Engel graph.
\end{abstract}

\maketitle

\section{Introduction}
Let $G$ be a group. For $x,y\in G$ put $[x,{}_1y]=[x,y]=x^{-1}y^{-1}xy$ and $[x,{}_{n+1}y]=[[x,{}_ny],y]$. An element $x\in G$ is a \emph{left Engel element} if for every $a\in G$ there is $n\geq1$ with $[a,{}_nx]=1$; the set of left Engel elements is denoted $L(G)$. The study of Engel elements goes back to Zorn \cite{Zorn1936}, Engel and Baer, in connection with characterizations of nilpotency. In particular, Baer \cite{Baer1957} proved that $L(G)=\mathrm{Fit}(G)$ for every finite group $G$, so that the degenerate part of any Engel-type graph on $G$ is governed by the Fitting subgroup.

The general paradigm of \emph{graphs defined on groups} associates with $G$ a graph whose vertex set is $G$ (or a subset thereof), with adjacency determined by a group-theoretic property of pairs of elements; see \cite{Cameron2024} for a survey in the Engel case. The Engel graph belongs to this family, with adjacency determined by the Engel condition. That is, $[x,{}_k y] \neq 1$ and $[y,{}_k x] \neq 1$ for every $k \geq 1$.

By Baer's theorem, every element of $\mathrm{Fit}(G)$ is isolated in this graph, so it is customary to delete them and study the induced subgraph on $G \setminus \mathrm{Fit}(G)$, sometimes denoted $E^-(G)$. 

Abdollahi's original paper \cite{Abdollahi2007} established several structural results for this graph: a finite group $G$ is soluble if the clique number of its Engel graph is at most $15$ (and this bound is sharp, realized by $A_5$); the index $|G:\mathrm{Fit}(G)|$ is bounded by a function of the clique number; and the three non-Engel groups with planar Engel graph were classified.

Later, Abdollahi himself suggested reversing the convention: defining the \emph{Engel graph} via pairs that \emph{satisfy} an Engel identity, rather than pairs that fail it. This complementary convention was adopted and developed by E. Detomi, A. Lucchini, and D. Nemmi \cite{DLN2023} and by A. Lucchini, P. Spiga, and D. Volta \cite{Volta-Spiga, Luchini-Spiga2, LS2025}, and is now the standard one in the active literature.

The (directed) Engel graph of a finite group $G$ has vertex set $G$, with an arc $x \to y$ whenever $[y,{}_n x] = 1$ for some $n \geq 1$. The associated undirected graph $\Gamma(G)$ joins $x$ and $y$ if $[x,{}_n y] = 1$ or $[y,{}_n x] = 1$ for some $n$. This graph is precisely the \emph{complement} of Abdollahi's original graph. To resolve the resulting name clash, P. Cameron et al. \cite{Cameron2024} recently proposed renaming Abdollahi's original construction the \emph{co-Engel graph}, reserving the unqualified term \emph{Engel graph} for the modern, complementary, directed notion. 

In this paper, we transfer these ideas to Lie algebras, continuing a series of papers on graphs associated with finite-dimensional Lie algebras: the nilpotent graph \cite{TGF}, the solvable graph \cite{TGF2}, and the comaximal graph \cite{TZG, TZG2}. For a finite-dimensional Lie algebra $L$ over a field $F$, the role of left Engel elements is played by the ad-nilpotent elements, and Engel's theorem asserts that $L$ is nilpotent if and only if every element of $L$ is ad-nilpotent. Following the modern convention, we define on $L^*=L\setminus\{0\}$ the \emph{Engel digraph} $\graphE(L)$, with an arc $x\to y$ whenever $(\ad x)^n(y)=0$ for some $n\geq 1$. Its underlying graph is denoted $\UgraphE(L)$, and its complement $\mathfrak{E}(L)$ is the \emph{co-Engel graph}. Motivated by the characterization of the nilradical by Bandman, Borovoi, Grunewald, Kunyavski\u{\i} and Plotkin \cite{Bandman2006}, we also introduce the \emph{strictly Engel digraph} $\graphE_S(L)$, a subdigraph of $\graphE(L)$.

Our main results are the following:

The out-neighbourhood of $x$ in $\graphE(L)$ is the Engel subalgebra $L_0(x)$ with $0$ and $x$ removed. In particular, $L$ is nilpotent if and only if $\graphE(L)$ is complete, nilpotent subalgebras give cliques, and the nilpotent graph of \cite{TGF} embeds in the Engel graph.

Over a finite field, $\UgraphE(L)$ is connected of diameter at most $2$, and if $L$ is supersolvable but not nilpotent, the diameter is exactly $2$ over any field. The nonzero ad-nilpotent elements are universal vertices; over algebraically closed fields and for completely solvable algebras, there are no others.

We compute the three graphs for all Lie algebras of dimension at most three over $\F_q$. For $q$ odd, the Engel digraphs of the three-dimensional algebras fall into exactly three isomorphism classes, and the simple algebra $\mathfrak{sl}_2(\F_q)$ shares its class with several solvable algebras; the strictly Engel digraph separates them, since $\graphE_S(\mathfrak{sl}_2(\F_q))$ has no arcs.

Finally, $\UgraphE(L)$ is a tree if and only if it is triangle-free, if and only if it is a star, and this is characterized in terms of Engel subalgebras. In the solvable and in the restricted case, the only nontrivial example is the two-dimensional non-abelian algebra over $\F_2$; a non-solvable example, if it exists, would be central simple over $\F_2$. We also classify the solvable Lie algebras with planar Engel graph.

The paper is organized as follows. Section 2 collects preliminaries on Lie algebras and graphs, and Section 3 studies Engel and strictly Engel elements. In Section 4, we define the three graphs, establish their basic properties, and compute them in dimension at most three. Section 5 deals with connectivity and universal vertices, Section 6 with trees, triangles, and planarity.

\section{Preliminaries}

\subsection*{Lie algebras.}
a Throughout, $L$ is a finite-dimensional Lie algebra over a field $F$, and we follow \cite{Humphreys, Jacobson} for standard terminology. We write $L^2=L'=[L,L]$, $L^k$ for the terms of the lower central series, $Z(L)$ for the center, and $C_L(S)$ for the centralizer of a subset $S$. The \emph{nilradical} $N(L)$ is the largest nilpotent ideal of $L$, and the \emph{radical} $R(L)$ is the largest solvable ideal. The algebra $L$ is \emph{simple} if it is non-abelian and has no nonzero proper ideals, and \emph{completely solvable} if $L^2$ is nilpotent. For $w\in L$, the \emph{adjoint map} is $\ad w(y)=[w,y]$.

Let $L$ be a finite-dimensional Lie algebra over a field $F$, and let $w\in L$ be a fixed element. The \emph{Fitting decomposition} of $L$ with respect to $\ad w$ is the decomposition of $L$ as a direct sum of vector subspaces: $L = L_0(w) \oplus L_1(w)$ where:
\begin{enumerate}
    \item $L_0(w)$ is the \emph{null component} (or nilpotent part), defined as:
    \[L_0(w) = \{ y \in L \mid (\ad w)^n(y) = 0 \text{ for some } n \in \mathbb{N}\}    \]
    \item $L_1(w)$ is the \emph{non-null component} (or invertible part), defined as:
    \[L_1(w) = \bigcap_{n=1}^{\infty} (\ad w)^n(L)    \]
\end{enumerate}
Furthermore, the subspace $L_0(w)$ is a Lie subalgebra of $L$, and $L_1(w)$ is an $L_0(w)$-module. We call $L_0(w)$ the \emph{Engel subalgebra} of $w$. Note that Engel subalgebras are self-normalizing.

The Engel subalgebra $L_0(w)$ should not be confused with the set $E(L)$ of ad-nilpotent elements introduced in Section 3. The set $E(L)$ depends only on $L$, and $x\in E(L)$ if and only if $L_0(x)=L$. In contrast, $L_0(x)$ depends on $x$ and records the elements on which $\ad x$ acts nilpotently. In general neither set contains the other. For instance, in $\mathfrak{sl}_2(F)$ with $\ch F\neq2$, $E(L)$ is the nilpotent cone, which is not a subspace, while $L_0(h)=Fh$. In the non-abelian two-dimensional algebra with $[x,y]=y$, $E(L)=Fy$ while $L_0(x)=Fx$.

\subsection*{Graphs.}
We follow \cite{Diestel} for graph-theoretic terminology. We write $K_n$ for the complete graph on $n$ vertices, $mK_n$ for the disjoint union of $m$ copies of $K_n$, $K_{1,m}$ for the star with $m$ leaves, $K_{k,\dots,k}$ for the complete multipartite graph with parts of size $k$, $\overline{\Gamma}$ for the complement of a graph $\Gamma$, and $\Gamma_1\vee\Gamma_2$ for the \emph{join} of two graphs, obtained from their disjoint union by joining every vertex of $\Gamma_1$ to every vertex of $\Gamma_2$. The clique number of $\Gamma$ is denoted $\omega(\Gamma)$. A \emph{spanning subgraph} of $\Gamma$ is a subgraph with the same vertex set as $\Gamma$. In a digraph $D$, a \emph{double arc} between $u$ and $v$ means that both $u\to v$ and $v\to u$ are arcs. The \emph{out-neighbourhood} of $u$ is $N^+_D(u)=\{v\mid u\to v\}$, and $u$ is a \emph{universal out-vertex} if $u\to v$ for every vertex $v\neq u$. The \emph{underlying graph} of $D$ joins $u\neq v$ whenever $u\to v$ or $v\to u$.

\section{Engel elements in a Lie algebra}

An element $x$ of a Lie algebra $L$ is called an \emph{Engel element} if $\ad x$ is nilpotent. We denote the set of Engel elements in $L$ by $E(L)$. We call $x$ \emph{strictly Engel} if $x\in E(L)$ and $[x,y]\in E(L)$ for all $y\in L$, and denote the set of all such by $E_S(L)$. The notion of a strictly Engel element was introduced by Bandman, Borovoi, Grunewald, Kunyavski\u{\i} and Plotkin in \cite{Bandman2006}, where they proved the following (see also \cite{Thompson}).

\begin{theorem}\cite[Theorem 3.20]{Bandman2006}
Let $L$ be a finite-dimensional Lie algebra over a field of characteristic $0$. The nilradical $N(L)$ of $L$ coincides with the set of all strictly Engel elements of $L$.
\end{theorem}

In general $N(L)\neq E(L)$: for example, $N(\mathfrak{sl}_2(\C))=0$, while $e\in\mathfrak{sl}_2(\C)$ is a nonzero Engel element.
 However, we do have equality if $L$ is completely solvable, as we will show next.
\par

A subalgebra $S$ of $L$ is said to be {\em triangulable} on $L$ if ${\rm ad}_{L} S = \{{\rm ad}_{L} x \mid x \in S\}$ is a Lie
algebra of linear transformations of $L$ which is triangulable over the algebraic closure of $F$. % CORRECTED: definitions of "nil on L" and nil(S) removed (not used)

\begin{theorem}\label{compsolv-NE}
Let $L$ be a completely solvable Lie algebra over any field. Then the nilradical, $N(L)$, coincides with $E(L)$.
\end{theorem}

\begin{proof} 
Over the algebraic closure of $F$, $L$ is supersolvable, by \cite[Lemma 2.4]{bn} and so $L$ is triangulable over $F$. The result now follows from \cite[Proposition 4.2]{btv}. 
\end{proof}

The above result may not be true if $L$ is solvable but not completely solvable. Indeed, for such algebras, $E(L)$ may not even be a subalgebra, as the following example shows.

\begin{example}\label{E-not-subspace} 
Let $F$ be a field of characteristic $p>0$, and let $L$ have basis $x,y,z,e_0,\ldots,e_{p-1}$ with $[x,y]=z$, $[e_i,z]=e_i$ for $0\leq i\leq p-1$, $[e_i,y]=ie_{i-1}$ for $0\leq i\le p-1$ (with $e_{-1}=0$), $[e_i,x]=e_{i+1}$ for $0\leq i\leq p-2$, and $[e_{p-1},x]=0$. Then $x,y\in E(L)$, but $[x,y]=z \notin E(L)$.   
\end{example}

% \begin{example}\label{E-not-subspace}
% Let $F$ be a field of characteristic $2$, and let $L$ have basis $x,y,z,e_0,e_1$ with
% nonzero brackets
% \[
% [x,y]=z,\quad [e_0,z]=e_0,\quad [e_1,z]=e_1,\quad [e_0,x]=e_1,\quad [e_1,y]=e_0 .
% \]
% Then $L$ is solvable and $N(L)=\langle e_0,e_1\rangle$. The maps $\ad x$ and $\ad y$ are
% nilpotent, but $\ad(x+y)$ interchanges $e_0$ and $e_1$, so $(\ad(x+y))^2$ is the identity on
% $\langle e_0,e_1\rangle$ and $x+y\notin E(L)$. Hence $E(L)$ is not a subspace. Moreover
% $[x,y]=z\notin E(L)$, since $\ad z$ is the identity on $\langle e_0,e_1\rangle$.
% \end{example}

Notice, however, that $E_S(L)=N(L)$ in the above example. Indeed, we know of no example where $E_S(L)\neq N(L)$. 

\begin{proposition} \label{E=ES}
If $E(L)=E_S(L)$ then $E(L)=N(L)$.
\end{proposition}

\begin{proof} 
Clearly, $N(L)\subseteq E(L)$. Also, $[E(L),L]=[E_S(L),L]\subseteq E(L)$, so $E(L)$   is a nilpotent ideal of $L$, whence $E(L)\subseteq N(L)$.
\end{proof}

The converse of Theorem \ref{compsolv-NE} fails: the equality $E(L)=E_S(L)=N(L)$ can hold although $L^2$ is not nilpotent.

\begin{example}\label{jac}
Let $F$ be a field of prime characteristic $p$, let
$$ e = \left[ \begin{array}{rrrrrrr}
0 & 1 & 0 & . & . & . & 0\\
0 & 0 & 1 & 0 & . & . & 0\\
\vdots &  &  &  &  &  & \vdots \\
0 & . & . & . & . & 0 & 1 \\
1 & 0 & . & . & . & . & 0
\end{array} \right], \hspace{.2cm}
f = \left[ \begin{array}{rrrrr}
0 & 0 & 0 & \ldots & 0 \\
0 & 1 & 0 & \ldots & 0 \\
0 & 0 & 2 & \ldots & 0 \\
\vdots &  &  &  & \vdots \\
0 & 0 & 0 & \ldots & p-1
\end{array} \right],
$$
and put $L = F e + F f + F^p$ with product $[a + {\bf x}, b + {\bf y}] = [a,b] + ({\bf x}b - {\bf y}a)$ for all $a, b \in F e + F f$ and ${\bf x}, {\bf y} \in F^p$. Then $L$ is solvable, and $L^2 = F e + F^p$ is not nilpotent. For $w=\alpha e+\beta f+\mathbf v$, the map $\ad w$ preserves $F^p$ and acts on it as
$\mathbf y\mapsto-\mathbf y(\alpha e+\beta f)$. The characteristic polynomial of
$\alpha e+\beta f$ is $t^p-\beta^{p-1}t-\alpha^p$. If $\alpha\neq0$, its constant term is
nonzero, so $\ad w$ is invertible on $F^p$. If $\alpha=0\neq\beta$, then $\ad w$ has the
nonzero eigenvalue $-\beta$ on $F^p$. In both cases $w\notin E(L)$. If $\alpha=\beta=0$, then
$\ad w$ maps $L$ into $F^p$ and annihilates $F^p$. Hence $E(L)=F^p=N(L)$, and since
$[F^p,L]\subseteq F^p$, also $E_S(L)=E(L)$. 
\end{example}

\section{The Engel Graphs of a finite-dimensional Lie algebra}

Throughout, for a finite-dimensional Lie algebra $L$ over a field $F$ we write $L^* := L \setminus \{0\}$. Unless stated otherwise, all graphs and digraphs associated with $L$ in this paper are defined on the vertex set $L^*$, excluding the zero element. This avoids $0$ acting as a trivial universal vertex, since $\ad(0) = 0$ identically forces $0 \to y$ and $y \to 0$ for every $y \in L$, which would distort connectivity- and diameter-type invariants.

\begin{definition}[co-Engel graph]
The graph $\mathfrak{E}(L)$ has vertex set $L^*$, with $x \sim y$ for $x \neq y$ if and only if 
\[(\ad\,y)^k(x) \neq 0 \ \text{ and } \ (\ad \,x)^k(y) \neq 0 \ \text{ for every } k \geq 1.\]
\end{definition}

\begin{definition}[Engel graph]
The directed graph $\graphE(L)$ on vertex set $L^*$ has an arc $x \to y$ ($x\neq y$) whenever $(\ad\,x)^n(y) = 0$ for some $n \geq 1$. The associated undirected graph joins $x$ and $y$ if $(\ad\,x)^n(y)=0$ or $(\ad\,y)^n(x)=0$ for some $n$.
\end{definition}

\begin{definition}[Strictly Engel graph]
The directed graph $\graphE_S(L)$ on vertex set $L^*$ has an arc $x\to y$ ($x\neq y$) whenever $(\ad\,x)^n(y) = 0$ for some $n \geq 1$ and $(\ad [x,w])^{n(w)} (y) = 0$ for some $n(w)$ and for every $w \in L$. 
\end{definition}

If we denote $\underline{\graphE}(L)$ as the underlying undirected graph of $\graphE(L)$, then $\mathfrak{E}(L) = \overline{\underline{\graphE}(L)}$, the complement of $\underline{\graphE}(L)$.

The following lemma is the basic tool of this paper: it translates arcs of $\graphE(L)$ into membership in Engel subalgebras.

\begin{lemma}\label{Out}
Let $x\in L^*$. Then $N^+_{\graphE(L)}(x)=L_0(x)\setminus\{0,x\}$. Consequently:
\begin{enumerate}
\item $x\sim y$ in $\UgraphE(L)$ if and only if $y\in L_0(x)$ or $x\in L_0(y)$;
\item for every $\lambda\in F^*$ with $\lambda\neq 1$, the vertices $x$ and $\lambda x$ are joined by a double arc; hence each punctured line $\langle x\rangle\setminus\{0\}$ is a clique of size $|F|-1$;
\item $x$ is a universal out-vertex of $\graphE(L)$ if and only if $x\in E(L)$.
\end{enumerate}
\end{lemma}

\begin{proof}
By definition, $x\to y$ if and only if $(\ad x)^n(y)=0$ for some $n\geq 1$, that is, $y\in L_0(x)$. Part (1) is immediate, and (2) follows from $\ad x(\lambda x)=0=\ad(\lambda x)(x)$. For (3), since $0,x\in L_0(x)$, we have $L\setminus\{0,x\}\subseteq L_0(x)$ if and only if $L_0(x)=L$, that is, if and only if $\ad x$ is nilpotent.
\end{proof}

Engel's theorem states that a finite-dimensional Lie algebra $L$ is nilpotent if and only if the adjoint action $\ad\,x$ is a nilpotent endomorphism for every $x\in L$. Then we have the following characterization of the Engel graph.

\begin{proposition}\label{nilpotent-K}
Let $L$ be a finite-dimensional Lie algebra over a field $F$. Then $L$ is nilpotent if and only if the Engel digraph $\graphE(L)$ is complete with double arcs. In that case $\mathfrak{E}(L)$ is edgeless.
\end{proposition}

\begin{proof}
By Engel's theorem, $L$ is nilpotent if and only if $E(L)=L$. By Lemma \ref{Out}(3), this holds if and only if every vertex of $\graphE(L)$ is a universal out-vertex, that is, if and only if $\graphE(L)$ is complete with double arcs.
\end{proof}

\begin{remark}\label{ideal-nilpotency}
Let $L$ be a finite-dimensional Lie algebra and let $I$ be an ideal of $L$ that is nilpotent of class $c$. Then $(\ad\,z)^{c+1}(L) = 0$ for every $z \in I$; that is, $\ad\,z$ is nilpotent as an operator on $L$.
\end{remark}

\begin{proposition}\label{coincidence}
Let $L$ be a finite-dimensional Lie algebra over a field $F$. If $L'$ is nilpotent, then $\graphE(L) = \graphE_S(L)$.
\end{proposition}

\begin{proof}
Let $x, w \in L$ be arbitrary. Then $[x,w] \in L'=[L,L]$. Since $L'$ is an ideal of $L$ and is nilpotent by hypothesis, Remark \ref{ideal-nilpotency} (applied with $I=L'$) gives that $\ad\,[x,w]$ is nilpotent as an operator on all of $L$; in particular $(\ad\,[x,w])^{n(w)}(y)=0$ for some $n(w)$, for every $y\in L$. Since $x,w$ were arbitrary, the second condition in the definition of $\graphE_S(L)$ holds automatically for every arc-candidate pair $(x,y)$. Hence $x \to y$ in $\graphE_S(L)$ if and only if $x\to y$ in $\graphE(L)$, for all $x, y \in L$.
\end{proof}

We do not know whether the converse of Proposition \ref{coincidence} holds. Example \ref{jac} shows the equality $E(L)=E_S(L)$, but it does not force $\graphE(L)=\graphE_S(L)$. In fact, ussing the notation of that example, let $\varepsilon_0=(1,0,\dots,0)\in F^p$. Then $[f,\varepsilon_0]=-\varepsilon_0 f=0$, so $\varepsilon_0\in L_0(f)$. On the other hand, $[f,e]=-e\in[f,L]$, and $\ad e$ acts on $F^p$ as ${\bf y}\mapsto-{\bf y}e$, which is invertible; hence $\varepsilon_0\notin L_0(e)$. So the arc $f\to\varepsilon_0$ lies in $\graphE(L)$ but not in $\graphE_S(L)$.

\subsection{Nilpotent subalgebras and the nilpotent graph}

\begin{lemma}\label{nilclique}
If $S$ is a nilpotent subalgebra of $L$, then $S\setminus\{0\}$ induces a complete subdigraph of $\graphE(L)$ with double arcs. In particular, if $F=\F_q$, the clique number of $\UgraphE(L)$ is at least $q^{\dim S}-1$.
\end{lemma}

\begin{proof}
Let $y,z\in S\setminus\{0\}$. Since $S$ is a subalgebra, it is $\ad y$-invariant, and $\ad y|_S$ is nilpotent because $S$ is nilpotent. Hence $(\ad y)^n(z)=0$ for some $n$, so $y\to z$; by symmetry also $z\to y$.
\end{proof}

Let $\Gamma_{\mathfrak N}(L)$ be the graph on $L^*$ in which $x\sim y$ if and only if the subalgebra $\langle x,y\rangle$ is nilpotent, and let $\mathcal D(L)$ be the graph on $L^*$ in which $x\sim y$ if and only if $x$ and $y$ are joined by a double arc in $\graphE(L)$. Let
\[\operatorname{Nil}(L)=\{x\in L\mid\langle x,y\rangle\text{ is nilpotent for all }y\in L\}.\]
The \emph{nilpotent graph} of $L$ introduced in \cite{TGF} is the subgraph of $\Gamma_{\mathfrak N}(L)$ induced on $L\setminus\operatorname{Nil}(L)$.

\begin{corollary}\label{nilgraph}
\begin{enumerate}
\item $\Gamma_{\mathfrak N}(L)\subseteq\mathcal D(L)\subseteq\UgraphE(L)$, each a spanning subgraph of the next;
\item $\operatorname{Nil}(L)\subseteq E(L)$;
\item the nilpotent graph of \cite{TGF} is a spanning subgraph of the subgraphs of $\mathcal D(L)$ and of $\UgraphE(L)$ induced on $L\setminus\operatorname{Nil}(L)$.
\end{enumerate}
\end{corollary}

\begin{proof}
(1) If $\langle x,y\rangle$ is nilpotent, then $x$ and $y$ are joined by a double arc, by Lemma \ref{nilclique} applied to $S=\langle x,y\rangle$. The second inclusion is clear.

(2) If $x\in\operatorname{Nil}(L)$, then $\langle x,y\rangle$ is nilpotent for every $y\in L$, so $y\in L_0(x)$ by Lemma \ref{nilclique}. Hence $L_0(x)=L$, that is, $x\in E(L)$.

(3) The vertex set of the nilpotent graph of \cite{TGF} is $L\setminus\operatorname{Nil}(L)$, which does not contain $0$, and its edges are those of $\Gamma_{\mathfrak N}(L)$ between such vertices. The claim now follows from (1).
\end{proof}

\begin{remark}\label{nilgraph-strict}
(1) If $\operatorname{Nil}(L)\neq0$, the nilpotent graph of \cite{TGF} is not a spanning subgraph of $\UgraphE(L)$, since its vertex set is smaller. By Corollary \ref{nilgraph}(2) and Lemma \ref{Out}(3), however, the missing vertices are universal vertices of $\UgraphE(L)$, that is, isolated vertices of $\mathfrak E(L)$.

\noindent (2) Both inclusions in Corollary \ref{nilgraph}(1) are strict in general. In $\mathfrak{sl}_2(F)$, $\ch F\neq2$, we have $e\to h$ because $e$ is ad-nilpotent, but $h\not\to e$ since $(\ad h)^n(e)=2^ne\neq0$; so $e\sim h$ in $\UgraphE(L)$ but not in $\mathcal D(L)$.

\noindent (3) Any two nonzero ad-nilpotent elements are joined by a double arc, by Lemma \ref{Out}(3), even when they generate a non-nilpotent subalgebra. For instance, $e\leftrightarrow f$ in $\mathfrak{sl}_2(F)$, but $\langle e,f\rangle=\mathfrak{sl}_2(F)$. Similarly, let $\ch F=2$ and $L=Fa+Fb+Fc$ with $[a,b]=b$, $[a,c]=c$ and $[b,c]=a$ \cite[Example 3.4]{TGF2}. Then $\ad b$ and $\ad c$ are nilpotent, so $b\leftrightarrow c$, but $\langle b,c\rangle=L$ is simple. So $\{b,c\}$ is an edge of $\mathcal D(L)$ but not of $\Gamma_{\mathfrak N}(L)$.

\noindent (4) If $|F|>2$, then $\Gamma_{\mathfrak N}(L)$ has no isolated vertices, since $x\sim\lambda x$ for $\lambda\in F\setminus\{0,1\}$. This fails over $\F_2$: in the algebra of (3) over $\F_2$, one checks that $\langle b,u\rangle$ is not nilpotent for every $u\in L\setminus\{0,b\}$, so $b$ is an isolated vertex of $\Gamma_{\mathfrak N}(L)$, while $b$ is a universal vertex of $\mathcal D(L)$.
\end{remark}

\subsection{Out-neighbourhoods in the strictly Engel digraph}

\begin{lemma}\label{OutS}
Let $x\in L^*$. Then
\[N^+_{\graphE_S(L)}(x)=\Bigl(L_0(x)\cap\bigcap_{z\in[x,L]}L_0(z)\Bigr)\setminus\{0,x\}.\]
\end{lemma}

\begin{proof}
The condition $(\ad[x,w])^{n}(y)=0$ for some $n$ says exactly that $y\in L_0([x,w])$, and $[x,w]$ runs over $[x,L]$ as $w$ runs over $L$.
\end{proof}

\begin{corollary}\label{univS}
Let $\dim L\geq 2$. The universal out-vertices of $\graphE_S(L)$ are exactly the nonzero elements of $E_S(L)$. In particular, every nonzero element of $N(L)$ is a universal out-vertex of $\graphE_S(L)$, and if $\ch F=0$ the universal out-vertices of $\graphE_S(L)$ are exactly the nonzero elements of $N(L)$, by \cite[Theorem 3.20]{Bandman2006}.
\end{corollary}

\begin{proof}
Let $I$ be the intersection in Lemma \ref{OutS}, a subspace of $L$. Since $\dim L\geq 2$, the set $L\setminus\{0,x\}$ spans $L$; hence $L\setminus\{0,x\}\subseteq I$ if and only if $I=L$. This holds if and only if $L_0(x)=L$ and $L_0(z)=L$ for all $z\in[x,L]$, that is, $x\in E(L)$ and $[x,L]\subseteq E(L)$. Finally, $N(L)\subseteq E_S(L)$ by Remark \ref{ideal-nilpotency}, since $N(L)$ is an ideal.
\end{proof}

\begin{remark}
By Corollary \ref{univS}, the question raised in Section 3, whether $E_S(L)=N(L)$ always holds, is a question about the digraph $\graphE_S(L)$: are its universal out-vertices exactly the nonzero elements of $N(L)$?
\end{remark}

\subsection{Cone-and-lines digraphs}

Several of the digraphs computed below share the following structure.

\begin{definition}\label{cone-lines}
Let $L$ be a finite-dimensional Lie algebra over a field $F$. The digraph  $\graphE(L)$ is said to have \emph{cone-and-lines type} $(n,m,k)$ if $L^*$ admits a partition
\[L^* = N \sqcup \ell^{(1)} \sqcup \cdots \sqcup \ell^{(m)},\]
where $|N|=n$, $|\ell^{(j)}|=k$, $1\leq  j\leq  m$ such that:
\begin{enumerate}
\item[(A)] every $u, v\in N$ with $u\neq v$ are joined by arcs $u\to v$ and $v\to u$;
\item[(B)] every $u\in N$ and every $v\in L^*\setminus N$ satisfy $u\to v$, and \emph{not} $v\to u$;
\item[(C)] for each $j$, every $u, v\in\ell^{(j)}$ with $u\neq v$ are joined by arcs $u\to v$ and $v\to u$;
\item[(D)] for $j\neq j'$, no vertex of $\ell^{(j)}$ has an arc (in either direction) to or from any vertex of $\ell^{(j')}$.
\end{enumerate}
\end{definition}

\begin{lemma}\label{cone-lines-iso}
Let $L_1, L_2$ be finite-dimensional Lie algebras over a field $F$. If $\graphE(L_1)$ and $\graphE(L_2)$ are of the same cone-and-lines type $(n,m,k)$, with respective partitions 
\[L_1^* = N_1 \sqcup \ell_1^{(1)} \sqcup \cdots \sqcup\ell_1^{(m)} \ \ \text{ and } \ \ L_2^* = N_2 \sqcup \ell_2^{(1)} \sqcup \cdots \sqcup \ell_2^{(m)},\] 
then $\graphE(L_1)\cong \graphE(L_2)$. Explicitly, for any bijection $\beta : N_1\longrightarrow N_2$, any permutation $\sigma\in S_m$, and any bijections $\gamma_j : \ell_1^{(j)} \longrightarrow \ell_2^{(\sigma(j))}$ with $1\leq j\leq  m$, the map $\varphi : L_1^* \longrightarrow L_2^*$ 
defined by 
\begin{enumerate}
    \item $\varphi|_{N_1}=\beta$, 
    %$\varphi(x) =\beta(x)$ for all $x\in N_1$ and
    \item $\varphi|_{\ell_1^{(j)}}=\gamma_j$. 
    %$\varphi(x) = \gamma_j(x)$ for all $x\in \ell_1^{(j)}$
\end{enumerate}
is an isomorphism of digraphs.
\end{lemma}

\begin{proof}
$\varphi$ is a bijection by construction, since it is assembled from bijections on each block of a partition of $L_1^*$ onto a matching partition of $L_2^*$. Furthermore, since the arc rule is expressed only in terms of membership in $N_1$ (respectively  $N_2$) and of lying on a common line, $u\to v$ in $\graphE(L_1)$ if and only if $\varphi(u)\to \varphi(v)$ in
$\graphE(L_2)$. Hence $\varphi$ is an isomorphism of digraphs.
\end{proof}

\begin{lemma}\label{cone-lines-graph}
Suppose that $\graphE(L)$ has cone-and-lines type $(n,m,k)$ with $n\geq1$ and $m\geq2$, with cone $N$. Then:
\begin{enumerate}
\item the in- and out-degrees in $\graphE(L)$ are:
\begin{center}
\begin{tabular}{lcc}
\hline
Vertex & out-degree & in-degree\\
\hline
$N$ & $n+mk-1$ & $n-1$\\
$L^*\setminus N$ & $k-1$ & $n+k-1$\\
\hline
\end{tabular}
\end{center}
\item $\UgraphE(L)\cong K_n\vee mK_k$; it is connected with diameter exactly $2$, and its clique number is $n+k$;
\item $\mathfrak{E}(L)$ is the disjoint union of $n$ isolated vertices and the complete $m$-partite graph $K_{k,\dots,k}$.
\end{enumerate}
\end{lemma}

\begin{proof}
(1) is a direct count from conditions (A)--(D). For (2), every vertex of $N$ is adjacent to all other vertices, each line is a clique, and vertices on distinct lines are non-adjacent; this is $K_n\vee mK_k$. Any two vertices are joined by a path of length at most $2$ through a vertex of $N\neq\emptyset$, and vertices on distinct lines are non-adjacent, so the diameter is $2$. A clique meets at most one line, so it has at most $n+k$ vertices, and $N$ together with one line attains this bound. (3) is the complement of (2).
\end{proof}

\subsection{Lie algebras of dimension at most two}

If $\dim L=1$, or more generally $L$ is abelian, then $\graphE(L)$ is complete with double arcs by Proposition \ref{nilpotent-K}, and $\graphE_S(L)=\graphE(L)$ by Proposition \ref{coincidence}.
Let now $L$ be the nonabelian $2$-dimensional Lie algebra over $F=\mathbb F_q$, with basis
$(x,y)$ and $[x,y]=y$. We write $w=\alpha x+\beta y\in L$ as $w=(\alpha,\beta)\in F^2$,
and put $N :=\langle y\rangle \setminus\{0\} %=\{(\alpha,\beta)\in L^*\mid \alpha=0\}
$, then $|N|=q-1$. Note that $\langle y\rangle = L' = N(L)$ is the nilradical of $L$, and $Z(L)=0$. 
The matrix of $\ad w$ in the basis $(x,y)$ is
\begin{equation}\label{adw-dim2}
\ad w=
\begin{pmatrix}
0&0\\
-\beta&\alpha
\end{pmatrix},
\end{equation}
with characteristic polynomial $\chi_{\ad w}(t) = t(t-\alpha)$.

\begin{proposition}\label{dim2-arc-classification}
Let $w\in L^*$.
\begin{enumerate}
\item If $w\in N$, then $w\to v$ in $\graphE(L)$ for every $v\in L^*\setminus\{w\}$. That is, $N$ is a set of universal out-vertices.
\item If $w\notin N$, then for $v\in L^*\setminus\{w\}$ there is an arc $w\to v$ in $\graphE(L)$ if and only if $v\in\langle w\rangle$. In particular, there are no arcs from $L^*\setminus N$ to $N$.
\item $L^*\setminus N$ is partitioned into $q$ lines $\langle w\rangle\setminus\{0\}$, each of
      size $q-1$. Each line induces a clique with double arcs in $\graphE(L)$, and there
      are no arcs, in either direction, between distinct lines.
\end{enumerate}
\end{proposition}

\begin{proof}
(1) If $w\in N$, then $(\ad w)^2=0$ and so $(\ad w)^2(v)=0$ for every $v\in L$.

(2) If $w\in L^*\setminus N$, then $\alpha\neq 0$, and $0$ and $\alpha$ are distinct eigenvalues of the matrix \eqref{adw-dim2}, so $\ad w$ is diagonalizable. Since $\ad w(w)=0$ and $\ad w(y)=\alpha y$, the eigenspaces are $\langle w\rangle$ and
$\langle y\rangle$, and $L=\langle w\rangle\oplus\langle y\rangle$ because $w\notin\langle y\rangle$. Write $v=\lambda w+\mu y$. Then
\[(\ad w)^n(v)=\alpha^n \mu y \ \text{ for } n\geq 1,\] 
which vanishes for some $n$ if and only if
$\mu=0$, that is, $v\in\langle w\rangle$. Every nonzero multiple of $w$ has first
coordinate $\lambda\alpha\neq0$, so $\langle w\rangle\cap N=\emptyset$.

(3) The space $L$ has $q+1$ lines, one of which is $\langle y\rangle=N\cup\{0\}$.
The remaining $q$ lines meet $\langle y\rangle$ only in $0$, and their nonzero elements
partition $L^*\setminus N$ into sets of size $q-1$. If $v=\lambda w$ with $w\notin N$ and
$\lambda\in F\setminus\{0,1\}$, then $v\notin N$, $v\in\langle w\rangle$ and
$w\in\langle v\rangle$, so both arcs $w\to v$ and $v\to w$ exist by (2). If
$w,v\in L^*\setminus N$ lie on distinct lines, then $v\notin\langle w\rangle$ and
$w\notin\langle v\rangle$, so neither arc exists by (2).
\end{proof}

\begin{figure}[H]
    \centering
\colorlet{nodo}{black}
\tikzset{
  vertice/.style={circle, draw=black, thick, fill=nodo, minimum size=2mm, inner sep=0pt},
  arista/.style={-{Stealth[length=2.2mm]}, thick, shorten >=0.5pt},
}

% ---------- Grafo 1 ----------
\begin{tikzpicture}
  \node[vertice] (c) at (0,0) {};
  \node[vertice] (a) at (0,2.3) {};
  \node[vertice] (b) at (0,-2.3) {};
  \draw[arista] (c) -- (a);
  \draw[arista] (c) -- (b);
\end{tikzpicture}\hskip2cm
% ---------- Grafo 2 ----------
\begin{tikzpicture}[scale=0.8]
  % vértices centrales (eje vertical)
  \node[vertice] (A) at (0, 1.1) {};
  \node[vertice] (B) at (0,-1.1) {};
  % pares exteriores, centrados en 90, 210 y 330 grados
  \node[vertice] (T1) at ( 65:3.3) {};
  \node[vertice] (T2) at (115:3.3) {};
  \node[vertice] (D1) at (185:3.3) {};
  \node[vertice] (D2) at (235:3.3) {};
  \node[vertice] (R1) at (305:3.3) {};
  \node[vertice] (R2) at (355:3.3) {};

  % aristas entre los centrales (en ambos sentidos)
  \draw[arista] (A) to[bend left=50] (B);
  \draw[arista] (B) to[bend left=50] (A);

  % cada central apunta a los seis vértices exteriores
  \foreach \c in {A,B}
    \foreach \v in {T1,T2,R1,R2,D1,D2}
      \draw[arista] (\c) -- (\v);

  % aristas dobles dentro de cada par
  \foreach \u/\v in {T1/T2, R1/R2, D1/D2} {
    \draw[arista] (\u) to[bend left=30] (\v);
    \draw[arista] (\v) to[bend left=30] (\u);
  }
\end{tikzpicture}
    \caption{Engel graphs for $q=2,3$}
    \label{fig:dim2} % CORRECTED (label was duplicated)
\end{figure}
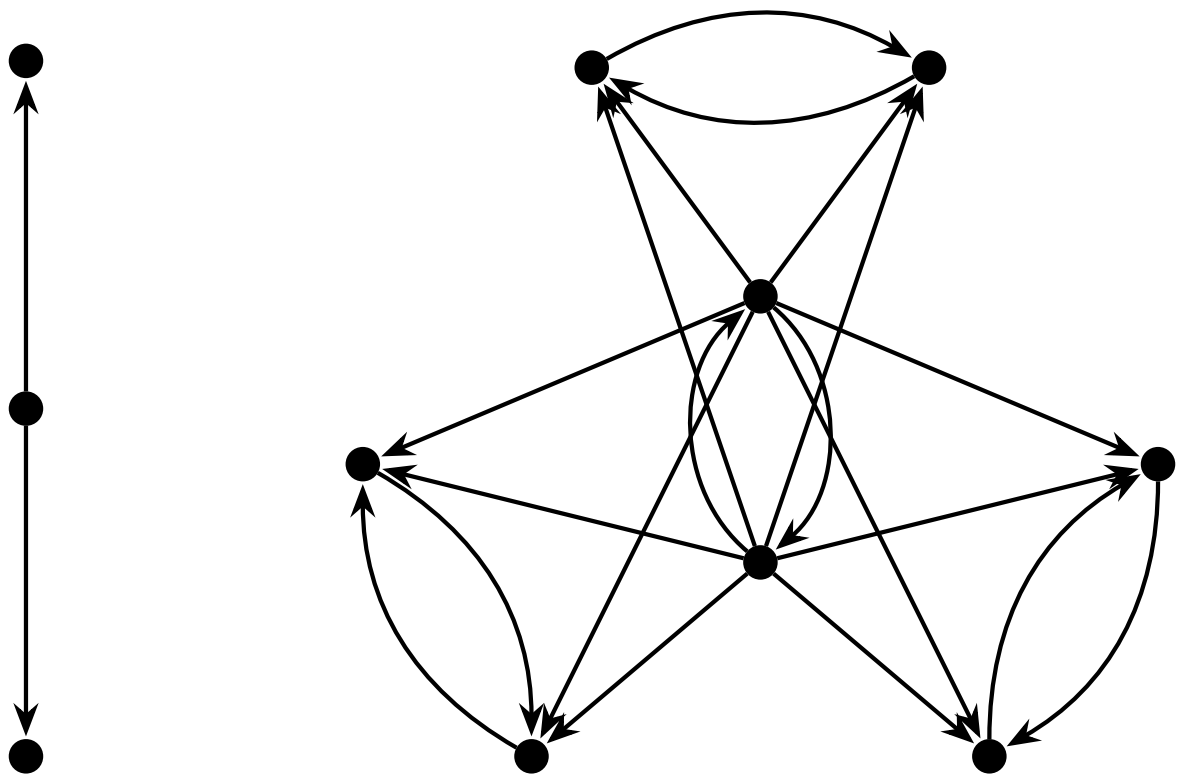

\begin{corollary}\label{dim2-structure}
Let $L$ be the non-abelian two-dimensional Lie algebra over $\F_q$. Then $\graphE(L)$ has cone-and-lines type $(q-1,q,q-1)$. Hence, by Lemma \ref{cone-lines-graph}, $\UgraphE(L)\cong K_{q-1}\vee qK_{q-1}$ is connected with diameter $2$ and clique number $2q-2$, and $\mathfrak{E}(L)$ is the disjoint union of $q-1$ isolated vertices and $K_{q-1,\dots,q-1}$ with $q$ parts. Moreover, $\graphE_S(L)=\graphE(L)$.
\end{corollary}

\begin{proof}
The first assertion is Proposition \ref{dim2-arc-classification}. Since $L'=\langle y\rangle$ is abelian, the last one follows from Proposition \ref{coincidence}.
\end{proof}

\subsection{Lie algebras of dimension three}

The nilpotent three-dimensional Lie algebras, namely the abelian algebra and the Heisenberg algebra (with $[x,y]=z$), have complete Engel digraphs with double arcs by Proposition \ref{nilpotent-K}.

\subsubsection{The simple Lie algebra $\mathfrak{sl}_2(\F_q)$}
Throughout this subsection, $F=\F_q$, with $q$ odd, and $L = \mathfrak{sl}_2(F)$ with the standard basis $(e,h,f)$, where
\[e = \begin{pmatrix} 
0 & 1 \\ 
0 & 0 
\end{pmatrix}, \ \ 
f = \begin{pmatrix} 
0 & 0 \\ 
1 & 0 
\end{pmatrix}, \ \ 
h = \begin{pmatrix} 
1 & 0 \\ 
0 & -1 
\end{pmatrix}\]
satisfying $[h,e]=2e$, $[h,f]=-2f$, and $[e,f]=h$. We write $x = ae+bh+cf \in L$ as the coordinate vector $x=(a,b,c)\in F^3$.

\begin{lemma} \label{spectral2}
Let $x=(a,b,c)\in L$ and set $Q(x) := b^2+ac$. Then 
\begin{enumerate}
    \item The eigenvalues of $\ad x$ are $0, 2\mu, -2\mu$, where $\mu^2 = Q(x)$.
    \item For $x \in L^*$, $\ad x$ is a nilpotent endomorphism of $L$ if and only if $Q(x)=0$.
    \item If $N := \{x\in L^*\mid Q(x)=0\}$, the nilpotent cone of $L^*$, then $|N| = q^2-1$.
    \item For every $x \in L^*$, $\operatorname{rank}(\ad x) = 2$, and consequently $\ker(\ad x) = \langle x \rangle$.
\end{enumerate}
\end{lemma}

\begin{proof}
The matrix of $\ad x$ in the basis $(e,h,f)$ is given by
\[\ad x=\begin{pmatrix} 
2b & -2a & 0\\ 
-c & 0 & a\\ 
0 & 2c & -2b
\end{pmatrix},\]
whose characteristic polynomial is $\chi_{\ad x}(t)=t\,(t^2-4Q(x))$.

(1) The roots of $\chi_{\ad x}$ are $0$ and $\pm2\mu$, where $\mu^2=Q(x)$.

(2) $\ad x$ is nilpotent if and only if $\chi_{\ad x}(t)=t^3$, that is, $4Q(x)=0$, which is
equivalent to $Q(x)=0$ since $q$ is odd.

(3) We count the solutions of $b^2+ac=0$ in $F^3$. If $a\neq0$, then $c=-b^2/a$ is
determined by $a$ and $b$, giving $(q-1)q$ solutions. If $a=0$, then $b=0$ and $c$ is
arbitrary, giving $q$ solutions. Hence $Q$ has $q^2$ zeros in $F^3$, and $|N|=q^2-1$.

(4) Since $\ad x(x)=0$, $\operatorname{rank}(\ad x)\leq2$. The $2\times2$ minors of the
matrix above include $-2a^2$, $-4b^2$ and $-2c^2$, and since $x\neq0$ and $q$ is odd, at
least one of them is nonzero. Hence $\operatorname{rank}(\ad x)=2$, and
$\ker(\ad x)=\langle x\rangle$.
\end{proof}

% \begin{proof}
% All of these results are widely known; see, for example, \cite{Carter, Humphreys, Jacobson} or \cite{Shotton}.
% \end{proof}

\begin{proposition}\label{E(L)-adjacency}
Let $x \in L^*$.
\begin{enumerate}
    \item  If $x \in N$, then $x \to y$ in $\graphE(L)$ for every $x \neq y \in L^*$. That is, $N$ is a set of universal vertices. 
    \item  If $x \notin N$, then $x \to y$ in $\graphE(L)$ for $x \neq y \in L^*$ if and only if $y \in \langle x \rangle$.
    \item The set $L^* \setminus N$ is partitioned into $q^2$ disjoint lines $\ell_1,\ldots,\ell_{q^2}$ (the nonzero elements of the $q^2$ one-dimensional subspaces of $L$ not contained in $N$), each of size $q-1$. If $\lambda\neq 0$, then $x$ and $\lambda x$ are always joined by double arcs in $\graphE(L)$; consequently, the restriction of $\graphE(L)$ to each line $\ell_i$ is a clique of size $q-1$, with no edges between distinct cliques.
\end{enumerate}
\end{proposition}

\begin{proof}
(1) By Lemma \ref{spectral2} (2), $\ad x$ is nilpotent on $L$, so $x$ is an Engel element, and $x \to y$ for every $y$.

(2) If $y = \lambda x$ for some $\lambda \in F^*$, then $\ad x(y) = 0$, so $x \to y$. Conversely, suppose $x \to y$, i.e.\ $(\ad x)^n(y) = 0$ for some $n \geq 1$. Since $Q(x) \neq 0$, the eigenvalues $0,2\mu,-2\mu$ of $\ad x$ given by Lemma \ref{spectral2}(1) are pairwise distinct (as $q$ is odd and $\mu\neq0$), so $\ad x$ is diagonalizable over $\F_q(\mu)$, and we can write $y = y_0+y_1+y_2$ along the three eigenspaces, then 
\[(\ad x)^n(y) = 0\cdot y_0 + (2\mu)^n y_1 + (-2\mu)^n y_2;\] 
since $2\mu \neq 0$, this vanishes for some $n\geq 1$ only if $y_1=y_2=0$. Then $y \in \ker(\ad x) = \langle x \rangle$ by Lemma \ref{spectral2} (4).

(3) Since $Q(\lambda x) = \lambda^2 Q(x)$ for $\lambda \in F$, a one-dimensional subspace $\ell$ either satisfies $\ell\setminus\{0\}\subseteq N$ or $\ell \cap N = \emptyset$. Thus $N$ is itself a union of one-dimensional subspaces (minus the origin), and by Lemma \ref{spectral2} (3), $|N|=q^2-1$; since each such subspace contributes exactly $q-1$ nonzero elements to $N$, the number of one-dimensional subspaces contained in $N\cup\{0\}$ is $q+1$. Further, $L$ has $q^2+q+1$ one-dimensional subspaces in total. Subtracting the $q+1$ subspaces contained in $N\cup\{0\}$ leaves $q^2$ one-dimensional subspaces entirely outside $N$, and each has exactly $q-1$ nonzero elements, giving the claimed partition of $L^*\setminus N$ into $q^2$ lines of size $q-1$. The clique statement is the ``if'' direction of (2), applied in both directions between $x$ and $\lambda x$. On the other hand, let $w, v\in L^*\setminus N$ lie on distinct lines, so $v\notin\langle w\rangle$ and $w\notin\langle v\rangle$. By (2), the arc $ w\to v$ cannot exist, as it would require $v\in\langle w\rangle$, similarly, for the arc $v\to w$. So neither arc exists, and $w, v$ are non-adjacent in $\underline{\graphE}(L)$.
\end{proof}

\begin{figure}[H]
    \centering
\begin{tikzpicture}[universal/.style={vertex,fill=red},
  vertex/.style={circle,draw=black,fill=green,inner sep=0pt,minimum size=5pt},
  arc/.style={-{Stealth[length=4pt,width=3pt]},line width=0.3pt,shorten >=1pt},
  dbl/.style={{Stealth[length=4pt,width=3pt]}-{Stealth[length=4pt,width=3pt]},line width=0.3pt,shorten >=1pt,shorten <=1pt}
]
  \def\rin{2}   % radius of the inner circle (universal vertices)
  \def\rout{4.3}  % radius of the outer circle (lines)

  % universal vertices u1,...,u8
  \foreach \i in {1,...,8}
    \node[universal] (u\i) at ({90-45*(\i-1)}:\rin) {};

  % lines: vertices a\j and b\j form the j-th line, j = 1,...,9
  \foreach \j in {1,...,9} {
    \node[vertex] (a\j) at ({90-40*(\j-1)+10}:\rout) {};
    \node[vertex] (b\j) at ({90-40*(\j-1)-10}:\rout) {};
  }

  % double arcs among the universal vertices
  \foreach \i [evaluate=\i as \s using int(\i+1)] in {1,...,7}
    \foreach \k in {\s,...,8}
      \draw[dbl] (u\i) -- (u\k);
  % arcs from every universal vertex to every vertex of the lines
  \foreach \i in {1,...,8}
    \foreach \j in {1,...,9} {
      \draw[arc] (u\i) -- (a\j);
      \draw[arc] (u\i) -- (b\j);
    }
  % inside each line: two curved arcs, one in each direction
  \foreach \j in {1,...,9} {
    \draw[arc] (a\j) to[bend left=25] (b\j);
    \draw[arc] (b\j) to[bend left=25] (a\j);
  }

  % redraw the vertices on top of the edges
  \foreach \i in {1,...,8} \node[universal] at (u\i) {};
  \foreach \j in {1,...,9} { \node[vertex] at (a\j) {}; \node[vertex] at (b\j) {}; }
\end{tikzpicture}
    
    \caption{Engel graph $\graphE(\mathfrak{sl}_2(\mathbb{F}_3))$}
    \label{fig:E(sl_2(3))}
\end{figure}
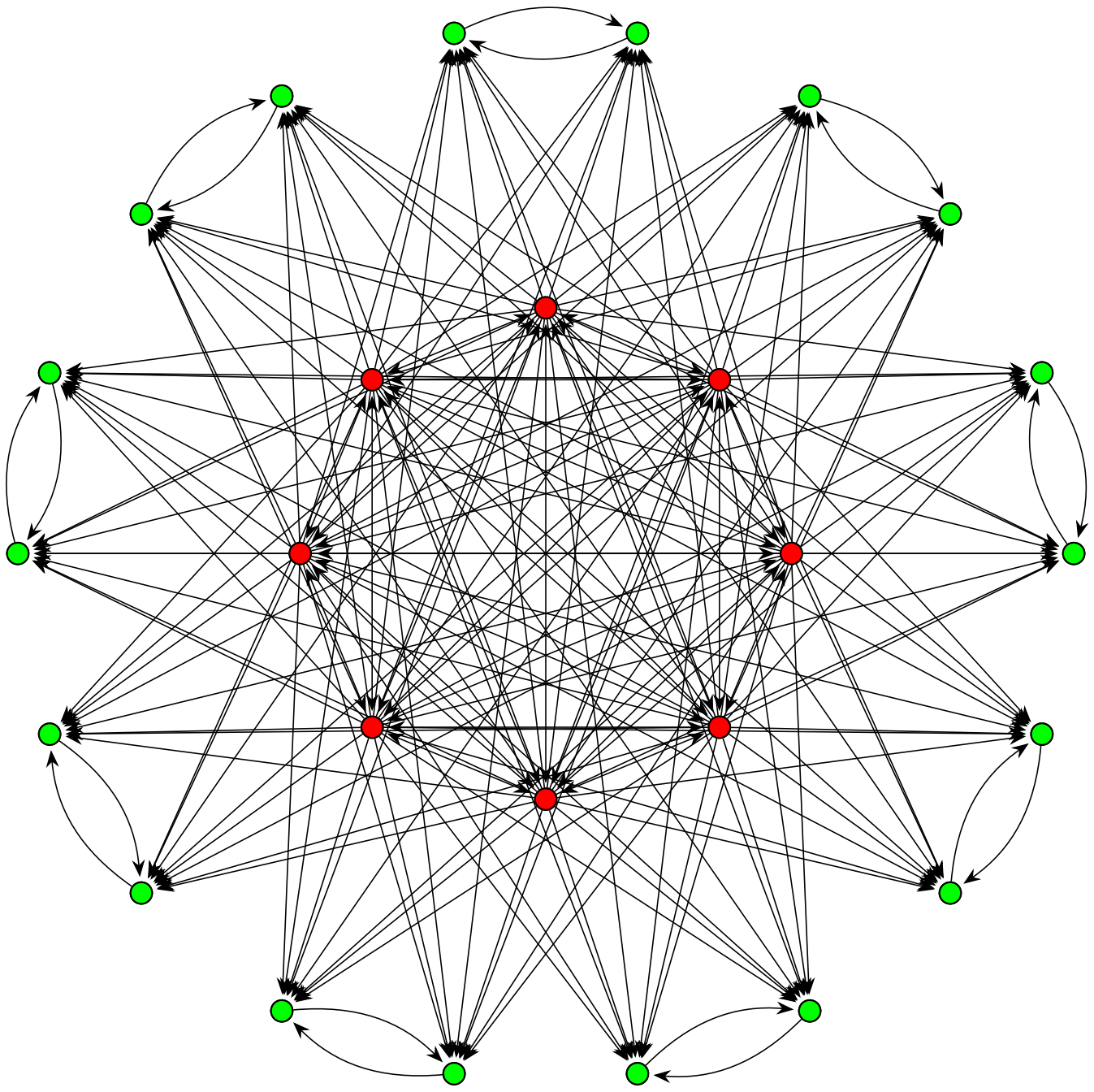

We now show that the extra condition defining the strictly Engel graph is never satisfiable in $\mathfrak{sl}_2$: the inclusion $\graphE_S(L) \subseteq \graphE(L)$ is maximally strict here.

\begin{definition}\label{regular}
An element $0\neq x\in L$ is called \emph{regular} if $Q(x)\neq 0$, and \emph{singular} otherwise.
\end{definition}

\begin{lemma}\label{Bilinear}
Let $Q(x)=b^2+ac$ for $x=(a,b,c)$ and $B(x,x'):=Q(x+x')-Q(x)-Q(x')$ the polarization of $Q$. Then:
\begin{enumerate}
\item $B$ is non-degenerate on $L$, and no $2$-dimensional subspace of $L$ is totally isotropic for $B$. Consequently, $Q$ is not identically zero on any $2$-dimensional subspace $W\leq  L$.
\item For every $2$-dimensional subspace $W\leq L$, at least $q-1$ of the $q+1$ lines of $W$ consist of regular elements.
\end{enumerate}
\end{lemma}

\begin{proof}
\emph{(1)} Writing $x=(a,b,c)$, $x'=(a',b',c')$, we have $B(x,x')=2bb'+ac'+a'c$. The associated symmetric matrix, in the basis $(e,h,f)$, is
\[S = \begin{pmatrix} 
0&0&1\\ 
0&2&0\\ 
1&0&0
\end{pmatrix},\]
with $\det(S)=-2 \neq 0$ since $q$ is an odd number. So $B$ is non-degenerate on the $3$-dimensional space $L$. Now suppose $W\leq  L$ is a $2$-dimensional subspace with $B(u,v)=0$ for all $u,v\in W$. Since $B$ is non-degenerate on $L$, $\dim W+\dim W^\perp=3$, so $\dim W^\perp=1$. But $W$ totally isotropic means $W\subseteq W^\perp$, forcing $\dim W\leq \dim W^\perp=1$, contradicting $\dim W=2$. So no such $W$ exists. Hence $Q|_W$ is a nonzero quadratic form (see \cite{EKM} for background on quadratic forms).

\noindent \emph{(2)} Fixing a basis $(u,v)$ of $W$, writing $x=su+tv\in W$ and using $Q(x)=\tfrac{1}{2} B(x,x)$ together with bilinearity and symmetry of $B$, we obtain
\[Q(su+tv) = Q(u)\,s^2 + B(u,v)\,st + Q(v)\,t^2,\]
so $Q|_W(s,t) := Q(su+tv) = \alpha s^2+\beta st+\gamma t^2$ with $\alpha=Q(u)$, $\beta=B(u,v)$, $\gamma=Q(v)$, with $(\alpha, \beta, \gamma) \neq (0,0,0)$. Every one-dimensional subspace of $W$ has a unique nonzero representative of the form $(r,1)$ for a unique $r\in\F_q$, or $(1,0)$. We bound the number of these at which $Q|_W$ vanishes.

\smallskip
\emph{(i)} If $\alpha\neq 0$, then the polynomial $Q|_W(r,1) = p(r) =\alpha r^2+\beta r+\gamma$ is nonzero over $\F_q$, hence has at most two roots. The representative $(1,0)$ gives $Q(1,0)=\alpha\neq 0$, so it does not contribute. Then the total number is at most $2$.

\smallskip
\emph{(ii)} If $\alpha=0$, then $(\beta,\gamma)\neq(0,0)$. The representative $(1,0)$ gives $Q(1,0)=0$, contributing exactly $1$ vanishing line. For the remaining representatives $(r,1)$, $p(r)=\beta r+\gamma$ has at most $1$ root. So, the total number is at most two.

\smallskip
In both cases, at most $2$ of the $q+1$ lines of $W$ vanish identically for $Q$, so at least $q-1$ of them consist of regular elements.
\end{proof}

\begin{theorem}\label{Empty-graph}
Let $q$ be an odd prime power and $L=\mathfrak{sl}_2(\F_q)$. The graph $\graphE_S(\mathfrak{sl}_2(\F_q))$ has no arcs, i.e., it is the empty digraph on $L^*$.
\end{theorem}

\begin{proof}
Let $x\in L^*$ be arbitrary. By Lemma \ref{spectral2} (4), we have $W:=\operatorname{im}(\ad x)$ %=\{[x,w]:w\in L\}$ 
is a $2$-dimensional subspace of $L$. Since $q$ is odd, by Lemma \ref{Bilinear} (2) follows that, $W$ contains at least two distinct lines of regular elements; pick two of them, spanned by $z_1=[x,w_1]$ and $z_2=[x,w_2]$ with $z_1,z_2$ regular and $z_1\notin \langle z_2\rangle$.  
Suppose toward contradiction that $x\to y$ in $\graphE_S(L)$ for some $y\in L^*$. By definition, taking $w=w_1$ and $w=w_2$ in turn, we need $(\ad z_i)^{n_i}(y)=0$ for some $n_i$, $i=1,2$. Since $z_i$ is regular, by Proposition \ref{E(L)-adjacency} (2) we have that $y\in \langle z_i\rangle$, for each $i=1,2$. But $\langle z_1\rangle \cap \langle z_2\rangle  
= 0$ since $z_1, z_2$ span distinct lines, so $y=0$. This contradicts $y\in L^*$. Hence, no such $y$ exists, and so  $\graphE_S(L)$ has no arcs.
\end{proof}

\begin{corollary}\label{sl2-graph}
For $q$ odd, $\graphE(\mathfrak{sl}_2(\F_q))$ has cone-and-lines type $(q^2-1,q^2,q-1)$. In particular, $\UgraphE(\mathfrak{sl}_2(\F_q))\cong K_{q^2-1}\vee q^2K_{q-1}$ is connected with diameter exactly $2$.
\end{corollary}

\begin{proof}
This is Proposition \ref{E(L)-adjacency} together with Lemma \ref{cone-lines-graph}.
\end{proof}

We use the following de Graaf's classification of solvable Lie algebras of dimension 3 over an arbitrary field \cite{Graaf}. For $w=\alpha x+\beta y+\gamma z\in L$ we write $\chi_w(t):=\det(tI-\ad w)$.

\begin{center}
\begin{tabular}{lll}
\hline
Algebra & Nonzero brackets & $\chi_w(t)$ \\
\hline
$L^1$ & (none) & $t^3$ \\
$L^2$ & $[x,y]=y,\ [x,z]=z$ & $t\,(t-\alpha)^2$ \\
$L^3_a$, $a\in\mathbb F_q$ & $[x,y]=z,\ [x,z]=ay+z$ & $t\,(t^2-\alpha t-a\alpha^2)$ \\
$L^4_a$, $a\in\mathbb F_q$ & $[x,y]=z,\ [x,z]=ay$ & $t\,(t^2-a\alpha^2)$ \\
\hline
\end{tabular}
\end{center}

\medskip

\subsubsection{The Lie algebras $L^2$, $L^3_a$ and $L^4_a$ with $a\neq0$}

Let $L$ be one of $L^2$, $L^3_a$ or $L^4_a$ over $\F_q$, with $a\neq0$ in the last two cases. Put $A=\langle y,z\rangle$, an abelian ideal containing $L'$, and $N=A\setminus\{0\}$, so that $|N|=q^2-1$. For $w=\alpha x+\beta y+\gamma z$, the map $\ad w$ sends $L$ into $A$, and $\ad w|_A=\alpha M$, where $M$ respectively is the matrix of $\ad x|_A$ in the basis $(y,z)$:
\[M=\begin{pmatrix}
1&0\\
0&1
\end{pmatrix},\qquad
M=\begin{pmatrix}
0&a\\
1&1
\end{pmatrix},\qquad
M=\begin{pmatrix}
0&a\\
1&0
\end{pmatrix}.\]
In each case $\det M\neq0$, since $a\neq0$.

\begin{proposition}\label{L2-arc-classification}
Let $w\in L^*$.
\begin{enumerate}
\item If $w\in N$, then $w\to v$ in $\graphE(L)$ for every $v\in L^*\setminus\{w\}$.
\item If $w\notin N$, then for $v\in L^*\setminus\{w\}$ there is an arc $w\to v$ in $\graphE(L)$ if and only if $v\in\langle w\rangle$.
\item $L^*\setminus N$ is partitioned into $q^2$ punctured lines, each a clique with double arcs, with no arcs between distinct lines.
\end{enumerate}
In particular, $\graphE(L)$ has cone-and-lines type $(q^2-1,q^2,q-1)$.
\end{proposition}

\begin{proof}
(1) If $\alpha=0$, then $\ad w$ maps $L$ into $A$ and annihilates $A$, so $(\ad w)^2=0$.

(2) If $\alpha\neq0$, then $\alpha M$ is invertible, so $\ad w|_A$ is invertible. Since $w\notin A$, we have $L=\langle w\rangle\oplus A$, and both summands are $\ad w$-invariant. Writing $v=v_0+v_1$ with $v_0\in\langle w\rangle$ and $v_1\in A$, we get $(\ad w)^n(v)=(\alpha M)^nv_1$ for $n\geq1$, which vanishes for some $n$ if and only if $v_1=0$. Every nonzero multiple of $w$ lies outside $A$, so there are no arcs from $w$ to $N$.

(3) Since $N\cup\{0\}=A$ is a subspace, every line of $L$ is either contained in $A$ or meets $A$ only in $0$. As $A$ contains $q+1$ lines and $L$ contains $q^2+q+1$, exactly $q^2$ lines meet $A$ only in $0$. The remaining assertions follow from (2) and Lemma \ref{Out}(2).
\end{proof}

\begin{corollary}\label{sl2-L2-isomorphic}
The Engel digraphs of $L^2$, $L^3_a$ and $L^4_a$ $(a\neq0)$ over $\F_q$ are pairwise isomorphic, and, if $q$ is odd, isomorphic to $\graphE(\mathfrak{sl}_2(\F_q))$. Their underlying graph is $K_{q^2-1}\vee q^2K_{q-1}$, connected with diameter exactly $2$ and with clique number $q^2+q-2$, and their co-Engel graph is the disjoint union of $q^2-1$ isolated vertices and $K_{q-1,\dots,q-1}$ with $q^2$ parts. The degrees are given by Lemma \ref{cone-lines-graph}(1). Moreover, $\graphE_S(L)=\graphE(L)$.
\end{corollary}

\begin{proof}
By Proposition \ref{L2-arc-classification} and Corollary \ref{sl2-graph}, all these digraphs have cone-and-lines type $(q^2-1,q^2,q-1)$, so they are isomorphic by Lemma \ref{cone-lines-iso}, and Lemma \ref{cone-lines-graph} gives the rest. Since $L'\subseteq A$ is abelian, $\graphE_S(L)=\graphE(L)$ by Proposition \ref{coincidence}.
\end{proof}

\begin{remark}\label{L2-ES}
Although $\graphE(L)\cong\graphE(\mathfrak{sl}_2(\mathbb F_q))$, the strictly Engel
digraphs are very different. Since $L'=\langle y,z\rangle$ is abelian, Proposition \ref{coincidence} gives $\graphE_S(L) =\graphE(L)$, whereas
$\graphE_S(\mathfrak{sl}_2(\mathbb F_q))$ has no arcs by Theorem \ref{Empty-graph}.
Thus the Engel digraph does not distinguish a solvable Lie algebra from a simple
one, while the strictly Engel digraph does.
\end{remark}

\subsubsection{The Lie algebra $L^3_0$}

Let $L=L^3_0$ over $\F_q$, with nonzero brackets $[x,y]=z$ and $[x,z]=z$. Put $A=\langle y,z\rangle$ and $N=A\setminus\{0\}$. For $w=\alpha x+\beta y+\gamma z$, the matrix of $\ad w$ in the basis $(x,y,z)$ is
\begin{equation}\label{adw-L30}
\ad w=
\begin{pmatrix}
0&0&0\\0&0&0\\
-(\beta+\gamma)&\alpha&\alpha
\end{pmatrix}.
\end{equation}
Put $c:=y-z$. Then $[x,c]=z-z=0$, and since $A$ is abelian, $c$ is central; in fact $\ad w=0$ if and only if $\alpha=0$ and $\beta+\gamma=0$, so $Z(L)=\langle c\rangle$.

\begin{proposition}\label{L30-arc-classification}
Let $w\in L^*$.
\begin{enumerate}
\item If $w\in N$, then $w\to v$ in $\graphE(L)$ for every $v\in L^*\setminus\{w\}$. That is, $N$ is a set of universal out-vertices.
\item If $w\notin N$, then for $v\in L^*\setminus\{w\}$ there is an arc $w\to v$ in $\graphE(L)$ if and only if $v\in\langle w,c\rangle$. In particular, the arcs from $w$ to $N$ are exactly those to $\langle c\rangle\setminus\{0\}$.
\item Let $\mathcal P$ be the set of planes $P\le L$ with $c\in P$ and $P\neq A$. Then $|\mathcal P|=q$, and the sets $P\setminus A$, $P\in\mathcal P$, partition $L\setminus A$ into $q$ blocks of size $q^2-q$. Each block induces a clique       with double arcs in $\graphE(L)$, and there are no arcs, in either direction, between distinct blocks.
\end{enumerate}
\end{proposition}

\begin{proof}
(1) If $\alpha=0$, then $\ad w$ maps $L$ into $A$ and annihilates $A$, so $(\ad w)^2=0$. 

(2) Let $\alpha\neq0$. The matrix \eqref{adw-L30} has rank $1$, so
$\dim\ker(\ad w)=2$. Since $\ad w(w)= \ad w(c) = 0$, and $w,c$ are linearly independent, we get $\ker(\ad w)=\langle w,c\rangle$. Moreover
$\ad w(z)=\alpha[x,z]=\alpha z$. Since $w\notin A$ and $(c,z)$ is a basis of $A$,
$(w,c,z)$ is a basis of $L$ consisting of eigenvectors, with eigenvalues $0, 0, \alpha$. Write $v=v_0+\mu z$ with $v_0\in\langle w,c\rangle$. Then 
\[(\ad w)^n(v) = \alpha^n \mu z \ \text{ for } n\geq 1,\] 
which vanishes for some $n$ if and only
if $\mu=0$, that is, $v\in\langle w,c\rangle$. Finally,
$\langle w,c\rangle\cap A=\langle c\rangle$, because $w\notin A$.

(3) The planes containing $\langle c\rangle$ correspond to the lines of the
$2$-dimensional space $L/\langle c\rangle$, so there are $q+1$ of them; one is $A$,
hence $|\mathcal P|=q$. For $P\in\mathcal P$ we have $P\cap A=\langle c\rangle$,
so $|P\setminus A|=q^2-q$. Every $w\in L\setminus A$ lies in the unique plane
$\langle w,c\rangle\in\mathcal P$, so the sets $P\setminus A$ partition $L\setminus A$.

Finally, let $w,v\in L\setminus A$ with $w\neq v$. If $v\in\langle w,c\rangle$, then
$\langle v,c\rangle=\langle w,c\rangle$, since both are planes and the first is
contained in the second; hence also $w\in\langle v,c\rangle$. By (2),
$w\to v$ if and only if $v\to w$ if and only if $w$ and $v$ lie in the same block.
\end{proof}

\begin{corollary}\label{L30-structure}
Let $L=L^3_0$ over $\F_q$.
\begin{enumerate}
\item The in- and out-degrees in $\graphE(L)$ are:
\medskip

\begin{center}
\begin{tabular}{l|c|c}
\hline
Vertex & out-degree & in-degree\\
\hline
$\langle c\rangle\setminus\{0\}=Z(L)\setminus\{0\}$ & $q^3-2$ & $q^3-2$\\
$A\setminus\langle c\rangle$ & $q^3-2$ & $q^2-2$\\
$L\setminus A$ & $q^2-2$ & $2q^2-q-2$\\
\hline
\end{tabular}
\end{center}
\medskip

\item $\underline{\graphE}(L^3_0)\cong K_{q^2-1}\vee qK_{q^2-q}$; in particular it is
      connected with diameter exactly $2$, and its clique number is $2q^2-q-1$.
\item The co-Engel graph $\mathfrak{E}(L^3_0)$ is the disjoint union of $q^2-1$ isolated vertices
 and the complete $q$-partite graph $K_{q^2-q,\dots,q^2-q}$.
\item $\graphE_S(L^3_0)=\graphE(L^3_0)$.
\end{enumerate}
\end{corollary}

\begin{proof}
(1) Vertices of $N$ have out-degree $q^3-2$ by
Proposition \ref{L30-arc-classification}(1). A vertex $v\in\langle c\rangle^*$
receives arcs from the other $q^2-2$ elements of $N$ and, by
Proposition \ref{L30-arc-classification}(2), from all $q^3-q^2$ elements of
$L\setminus A$. A vertex of $A\setminus\langle c\rangle$ receives arcs only from
the other elements of $N$. A vertex $w\in L\setminus A$ sends arcs to the
$q^2-2$ elements of $\langle w,c\rangle^*\setminus\{w\}$, and receives arcs from the
$q^2-1$ elements of $N$ and the other $q^2-q-1$ elements of its block.

(2) and (3) By Proposition \ref{L30-arc-classification}, every vertex of $N$ is
adjacent to all other vertices, each block is a clique, and vertices in distinct
blocks are non-adjacent. Since $q\geq 2$, there are at least two blocks, so the
diameter is exactly $2$. A maximum clique consists of $N$ together with one block.
Statement (3) is the complement of (2).

(4) $L'=\langle z\rangle$ is abelian, so Proposition \ref{coincidence} applies.
\end{proof}

\subsection{Three-dimensional Lie algebras over $\F_q$, $q$ odd}

Collecting the results of this section, we obtain a complete description of the Engel digraphs of all three-dimensional Lie algebras over $\F_q$, $q$ odd.

\begin{theorem}\label{dim3}
Let $q$ be odd and let $L$ be a three-dimensional Lie algebra over $\F_q$. Then $\graphE(L)$ is isomorphic to exactly one of the following digraphs:
\begin{enumerate}
\item the complete digraph with double arcs on $q^3-1$ vertices; this happens if and only if $L$ is nilpotent, that is, $L\cong L^1$ or $L\cong L^4_0$;
\item the digraph of cone-and-lines type $(q^2-1,q^2,q-1)$; this happens if and only if $L\cong L^2$, $L^3_a$ $(a\neq 0)$, $L^4_a$ $(a\neq 0)$ or $\mathfrak{sl}_2(\F_q)$;
\item $\graphE(L^3_0)$, described in Proposition \ref{L30-arc-classification} and Corollary \ref{L30-structure}.
\end{enumerate}
Moreover, $\graphE_S(L)$ has no arcs if $L\cong\mathfrak{sl}_2(\F_q)$, and $\graphE_S(L)=\graphE(L)$ otherwise.
\end{theorem}

\begin{proof}
If $L$ is not solvable, then $L\cong \mathfrak{sl}_2(\F_q)$, and if $L$ is solvable, it is one of $L^1$, $L^2$, $L^3_a$, $L^4_a$ by \cite{Graaf}. The three cases follow from Proposition \ref{nilpotent-K} and Corollaries \ref{sl2-L2-isomorphic} and \ref{L30-structure}. The three digraphs are pairwise non-isomorphic: the underlying graph in case (1) is complete, whereas in cases (2) and (3) it has diameter $2$, and the clique numbers in cases (2) and (3) are $q^2+q-2$ and $2q^2-q-1$, which differ since $q\geq 3$. The last assertion follows from Theorem \ref{Empty-graph}, Proposition \ref{coincidence} and Remark \ref{L2-ES}, because $L'$ is abelian in every solvable case.
\end{proof}

\section{Connectivity and universal vertices}\label{sec:general} 

\subsection{Connectivity}

The following is proved in \cite[Corollary 1.3]{varea}.

\begin{theorem}\label{varea}
Let $F$ be a perfect field of type $C_1$ of arbitrary characteristic. Then every nonzero Lie algebra over $F$ contains nonzero ad-nilpotent elements.
\end{theorem}

Every finite field is perfect and is $C_1$ by the Chevalley--Warning theorem. Hence, if $F$ is finite and $L\neq 0$, then $E(L)\neq \{0\}$ by Theorem \ref{varea}. This gives the following result.

\begin{theorem}\label{Conn}  
If $L$ is a Lie algebra over a finite field $F$, then $\UgraphE(L)$ is connected with diameter at most $2$.
\end{theorem}

\begin{proof}
Elements of $E(L)\setminus\{0\}$ are adjacent to every other vertex, by Lemma \ref{Out}(3). By Theorem \ref{varea}, there exists $0\neq n\in E(L)$. If $x,y\in L\setminus E(L)$, then $x\sim n\sim y$ is a path of length two.
\end{proof}

\begin{theorem}\label{compsolv}
Let $L$ be a Lie algebra with $L^2$ nilpotent, and let $E_N(L)$ be the set of elements that act nilpotently on $N(L)$. Then $E_N(L)=N(L)$.
\end{theorem}

\begin{proof}
Put $N=N(L)$. Let $x\in E_N(L)$ and suppose that $(\ad x)^k(N)=0$. Then $B=Fx+N$ is nilpotent, as an easy induction proof shows that $(Fx+N)^{mk}\subseteq N^{m+1}$. Moreover, $[L,B]\subseteq L^2\subseteq N$, so $B$ is an ideal of $L$. It follows that $B=N$, whence $E_N(L)\subseteq N$. The reverse inclusion is clear.
\end{proof}

\begin{corollary}\label{supersolvable} 
Let $L$ be a supersolvable Lie algebra over any field $F$ that is not nilpotent. Then $\UgraphE(L)$ is connected with diameter two.
\end{corollary}

\begin{proof}
Let $x\in L\setminus N(L)$. By Theorem \ref{compsolv}, $\ad x$ does not act nilpotently on $N(L)$. Since $L$ is supersolvable, $\ad x|_{N(L)}$ has a nonzero eigenvalue $\lambda\in F$. Let $n\in N(L)$ satisfy $[x,n]=\lambda n$. Then $(\ad x)^k(x+n)=\lambda^k n\neq 0$ for all $k\geq1$. Moreover $\ad(x+n)(x)=[n,x]=-\lambda n$ and $\ad(x+n)(n)=[x,n]=\lambda n$, so $(\ad(x+n))^k(x)=-\lambda^k n\neq 0$ for all $k\geq1$. Hence $x$ and $x+n$ are not adjacent, and the diameter is at least $2$.

On the other hand, $N(L)\neq 0$ because $L$ is solvable and nonzero, and every nonzero element of $N(L)$ is ad-nilpotent by Remark \ref{ideal-nilpotency}, hence adjacent to every vertex by Lemma \ref{Out}(3). So any two vertices are joined by a path of length at most $2$.
\end{proof}

\subsection{Universal vertices}

By Lemma \ref{Out}(3), every nonzero ad-nilpotent element is a universal vertex of $\UgraphE(L)$. We now show that, in two important cases, there are no others.

\begin{lemma}\label{universal-closed}
Let $L$ be a Lie algebra over a field $F$, and let $x\in L\setminus E(L)$. If $\ad x$ has a nonzero eigenvalue in $F$, then $x$ is not a universal vertex of $\UgraphE(L)$. In particular, if $F$ is algebraically closed, then the universal vertices of $\UgraphE(L)$ are exactly the elements of $E(L)\setminus\{0\}$.
\end{lemma}

\begin{proof}
Let $\lambda\neq0$ be an eigenvalue of $\ad x$ in $F$, and let $y\neq0$ satisfy $[x,y]=\lambda y$. Since $x\in\ker\ad x$ and $\lambda\neq0$, we have $y\notin Fx$; hence $x+y\neq 0$ and $x+y\neq x$. Now $(\ad x)^n(x+y)=\lambda^n y\neq0$ for all $n\geq1$, so $x\not\to x+y$. Moreover, $\ad(x+y)(x)=[y,x]=-\lambda y$ and $\ad(x+y)(y)=[x,y]=\lambda y$, so $(\ad(x+y))^n(x)=-\lambda^n y\neq 0$ for all $n\geq1$, and $x+y\not\to x$. Thus $x$ and $x+y$ are not adjacent. If $F$ is algebraically closed and $x\notin E(L)$, then $\ad x$ is not nilpotent and so has a nonzero eigenvalue in $F$. The reverse inclusion is Lemma \ref{Out}(3).
\end{proof}

\begin{theorem}\label{universal-compsolv}
Let $L$ be a completely solvable Lie algebra over any field. Then the universal vertices of $\UgraphE(L)$ are exactly the elements of $E(L)\setminus\{0\}=N(L)\setminus\{0\}$.
\end{theorem}

\begin{proof}
By Theorem \ref{compsolv-NE}, $E(L)=N(L)=:N$, and by Lemma \ref{Out}(3) every element of $N\setminus\{0\}$ is a universal vertex. Conversely, let $x\notin N$. By Theorem \ref{compsolv}, $\ad x$ does not act nilpotently on $N$. Since $\ad x$ preserves each term $N^k$ of the lower central series of $N$, it acts non-nilpotently on some factor $M=N^k/N^{k+1}$. Put $\bar L=L/N^{k+1}$, with projection $\pi$, and write $\bar u=\pi(u)$. Then $M$ is an abelian ideal of $\bar L$, as $[N^k,N^k]\subseteq N^{k+1}$.

Let $M=M_0\oplus M_1$ be the Fitting decomposition of $\ad\bar x|_M$. Then $M_1\neq0$, and $\ad\bar x$ is invertible on $M_1$. Choose $y\in N^k$ with $0\neq\bar y\in M_1$. Then $(\ad\bar x)^n(\bar y)\neq0$ for all $n$. Since $M$ is abelian, $\ad(\bar x+\bar y)$ agrees with $\ad\bar x$ on $M$, so
\[(\ad(\bar x+\bar y))^n(\bar x)=-(\ad\bar x)^n(\bar y)\neq0\qquad(n\geq1).\]
Since $(\ad\bar x)^n(\bar x+\bar y)=(\ad\bar x)^n(\bar y)\neq0$ as well, we get $\bar x+\bar y\notin\bar L_0(\bar x)$ and $\bar x\notin\bar L_0(\bar x+\bar y)$. As $y\in N$, we have $x+y\notin N$, so $x+y\neq0$, and $x+y\neq x$. Since $(\ad\bar u)^n(\bar v)=\pi((\ad u)^n(v))$, we have $\pi(L_0(u))\subseteq\bar L_0(\bar u)$ for all $u\in L$. Therefore $x+y\notin L_0(x)$ and $x\notin L_0(x+y)$, and $x$ is not adjacent to $x+y$. So $x$ is not a universal vertex.
\end{proof}

\section{Trees, triangles and planarity}

\begin{lemma}\label{selfcent}
If $L$ is solvable, then $C_L(N(L))\subseteq N(L)$.
\end{lemma}

\begin{proof}
Put $N=N(L)$ and $C=C_L(N)$, an ideal of $L$. Suppose $C\not\subseteq N$. Then $C/(C\cap N)$ is a nonzero ideal of $L/(C\cap N)$, so there is an ideal $A$ of $L$ with $C\cap N\subsetneq A\subseteq C$ such that $A/(C\cap N)$ is a minimal ideal of $L/(C\cap N)$. Since $L$ is solvable, this minimal ideal is abelian, so $[A,A]\subseteq C\cap N$. Hence $[[A,A],A]\subseteq [N,C]=0$, and $A$ is a nilpotent ideal of $L$. Therefore $A\subseteq N\cap C$, a contradiction.
\end{proof}

\subsection{Trees}

\begin{theorem}\label{Trees}
Let $L\neq 0$ be a Lie algebra over a field $F$ and $\Gamma=\UgraphE(L)$. The following are equivalent:
\begin{enumerate}
\item[(a)] $\Gamma$ is triangle-free;
\item[(b)] $\Gamma$ is a tree;
\item[(c)] $\Gamma$ is a star (including $K_1$ and $K_2$);
\item[(d)] one of the following holds:
\begin{enumerate}
\item[(i)] $F=\F_3$ and $\dim L=1$;
\item[(ii)] $F=\F_2$, $E(L)=\{0,x\}$ for some $x\in L^*$, and $L_0(y)=\F_2 y$ for every $y\in L\setminus E(L)$.
\end{enumerate}
\end{enumerate}
In case (ii), $\Gamma\cong K_{1,2^d-2}$ with center $x$, where $d=\dim L$, and $C_L(u)=\F_2u$ for every $u\in L^*$.
\end{theorem}

\begin{proof}
(c)$\Rightarrow$(b)$\Rightarrow$(a) is clear.

(a)$\Rightarrow$(d). If $F$ is infinite, every line is an infinite clique by Lemma \ref{Out}(2). If $F=\F_q$ with $q\geq 4$, every line is a clique on at least three vertices. Hence $F\in\{\F_2,\F_3\}$. By Theorem \ref{varea} there is $x\in E(L)\setminus\{0\}$, and by Lemma \ref{Out}(3) the nonzero elements of $E(L)$ are universal vertices of $\Gamma$.

If $F=\F_3$, then $x\neq -x\in E(L)$. If $\dim L\geq 2$, any third vertex forms a triangle with $x$ and $-x$. Hence $\dim L=1$.

If $F=\F_2$ and $E(L)$ had two distinct nonzero elements, then $\dim L\geq 2$, so $|L^*|\geq 3$, and these two universal vertices together with any third vertex would form a triangle. Hence $E(L)=\{0,x\}$. A triangle-free graph with a universal vertex $x$ has no edges among the remaining vertices.

Let $y\in L\setminus E(L)$ and suppose that $L_0(y)$ contains some $z\notin\{0,y\}$. Then $y\to z$, so $z=x$. Since $L_0(y)$ is a subspace, also $x+y\in L_0(y)$. But $x+y\notin\{0,x,y\}$, so $y\sim x+y$ is an edge between two vertices different from $x$, a contradiction. Thus $L_0(y)=\F_2y$.

(d)$\Rightarrow$(c). In case (i), $\Gamma=K_2$. In case (ii), let $y,z\in L\setminus E(L)$ be distinct. Then $z\notin\F_2y=L_0(y)$ and $y\notin L_0(z)$, so $y\not\sim z$ by Lemma \ref{Out}(1). Hence every edge contains $x$, and $\Gamma\cong K_{1,2^d-2}$.

Finally, in case (ii), $C_L(y)\subseteq L_0(y)=\F_2y$ for $y\notin E(L)$. If $z\in C_L(x)\setminus\{0,x\}$, then $z\notin E(L)$ and $x\in C_L(z)=\F_2 z$, a contradiction. Thus $C_L(x)=\F_2x$.
\end{proof}

\begin{corollary}\label{solvtrees}
Let $L\neq 0$ be solvable. Then $\UgraphE(L)$ is a tree if and only if $L$ is one of the following:
\begin{enumerate}
\item the one-dimensional algebra over $\F_2$ or $\F_3$;
\item the non-abelian two-dimensional algebra over $\F_2$, with basis $x,y$ and $[x,y]=y$. In this case $\UgraphE(L)$ is the path $x - y - (x+y)$.
\end{enumerate}
\end{corollary}

\begin{proof}
Suppose $\UgraphE(L)$ is a tree, $F=\F_2$ and $\dim L\geq 2$, so that we are in case (ii) of Theorem \ref{Trees}. Since $L$ is solvable, $N(L)\neq 0$, and $N(L)\subseteq E(L)$ by Remark \ref{ideal-nilpotency}; hence $N(L)=\F_2 x$. By Lemma \ref{selfcent}, $C_L(N(L))=N(L)$, so the map $L\to\mathfrak{gl}(N(L))\cong\F_2$, $z\mapsto\ad z|_{N(L)}$, has kernel $N(L)$, and $\dim L\leq 2$. If $L$ were abelian, $E(L)=L$ would have three nonzero elements. Hence $L$ is the non-abelian two-dimensional algebra.

Conversely, for $[x,y]=y$ over $\F_2$ we have $E(L)=\{0,y\}$, while $L_0(x)=\F_2x$ and $L_0(x+y)=\F_2(x+y)$. Theorem \ref{Trees} then gives the path $x - y - (x+y)$; see Figure \ref{fig:dim2}.
\end{proof}

\begin{proposition}\label{simple-reduction}
Suppose there is a non-solvable Lie algebra over $\F_2$ whose Engel graph is a tree, and let $L$ be one of minimal dimension. Then:
\begin{enumerate}
\item $L$ is central simple;
\item $L$ has exactly one nonzero ad-nilpotent element;
\item for every $y\in L\setminus E(L)$, the Engel subalgebra $L_0(y)=\F_2y$ is a one-dimensional Cartan subalgebra of $L$.
\end{enumerate}
\end{proposition}

\begin{proof}
By Theorem \ref{Trees}, $L$ satisfies (d)(ii); this gives (2), $L_0(y)=\F_2y$ for $y\notin E(L)$, and $C_L(u)=\F_2u$ for all $u\in L^*$.

\emph{Step 1: $N(L)=0$, hence $R(L)=0$.} By Remark \ref{ideal-nilpotency}, $N(L)\subseteq E(L)=\{0,x\}$. If $N(L)=\F_2x$, the map $L\to\mathfrak{gl}(\F_2x)\cong\F_2$, $z\mapsto\ad z|_{\F_2x}$, has kernel $C_L(x)=\F_2x$, so $\dim L\leq 2$ and $L$ is solvable, a contradiction. Thus $N(L)=0$. If $R(L)\neq 0$, the last nonzero term of its derived series would be a nonzero abelian ideal of $L$, contradicting $N(L)=0$.

\emph{Step 2: $L$ is simple.} Let $I$ be a minimal ideal of $L$. If $I$ were solvable, then $I\subseteq R(L)=0$; hence $I$ is non-solvable. Since $(\ad_I u)^n(v)=(\ad_L u)^n(v)$ for $u,v\in I$, the graph $\UgraphE(I)$ is the subgraph of the tree $\UgraphE(L)$ induced on $I\setminus\{0\}$. It is connected, since $I$ has a nonzero element that is ad-nilpotent on $I$ (Theorem \ref{varea}), and such an element is a universal vertex of $\UgraphE(I)$ (Lemma \ref{Out}(3) applied to $I$). Hence $\UgraphE(I)$ is a tree, and minimality gives $I=L$. So $L$ has no nonzero proper ideals and, being non-abelian, is simple.

\emph{Step 3: $L$ is central.} The centroid $\Gamma$ of the simple algebra $L$ is a field extension of $\F_2$ \cite{Jacobson}. Every $\gamma\in\Gamma$ commutes with $\ad y$, so $L_0(y)$ is a nonzero $\Gamma$-subspace and $\dim_{\F_2}L_0(y)\geq[\Gamma:\F_2]$. Taking $y\notin E(L)$, which exists because $L$ is not nilpotent, we get $[\Gamma:\F_2]=1$.

\emph{Step 4: Cartan subalgebras.} Engel subalgebras are self-normalizing (Section 2). Since $L_0(y)=\F_2y$ is nilpotent, it is a Cartan subalgebra. (We do not need \cite[Theorem 1]{barnes}, which requires $|F|\geq\dim L$.)
\end{proof}

\begin{remark} 
If a non-solvable example exists then there is a simple example. Such an example would be rank one, in the sense that the Cartan subalgebras would be one-dimensional, and hence central simple, so we could pass to the algebraic closure. Skryabin has shown in \cite{sk}  that, over an algebraically closed field of characteristic two, there is no simple Lie algebra of absolute toral rank one. However, in characteristic two, there are Lie algebras of rank one and absolute toral rank two. The only three-dimensional simple Lie algebra over a field of characteristic two is $W(1:1)^{(1)}$, but this has three non-zero nilpotent elements. In fact, all of the known simple Lie algebras over a field of characteristic two appear to have more than one nilpotent element, so the two-dimensional non-abelian Lie algebra over $\F_2$ seems to be the only $L$ of dimension greater than one such that $\graphE(L)$ is a tree. However, we are unable to prove this at the moment. Nevertheless, we can prove it for restricted Lie algebras. 
\end{remark}

\begin{example}\label{F2simple}
Let $L$ be the three-dimensional algebra over $\F_2$ with basis $e_1,e_2,e_3$ and brackets $[e_1,e_2]=e_3$, $[e_2,e_3]=e_1$, $[e_3,e_1]=e_2$. It is perfect, hence not solvable. For $x=ae_1+be_2+ce_3$, the characteristic polynomial of $\ad x$ is $t(t+a+b+c)^2$. 
Hence $E(L)=\{x\mid a+b+c=0\}$ is a plane, and its three nonzero elements form a triangle in $\UgraphE(L)$. A direct computation shows that $\UgraphE(L)$ has $15$ edges and $13$ triangles.
\end{example}

\begin{proposition}\label{Restricted}
Let $L$ be a restricted Lie algebra (see \cite{sf}) over a finite field $F$ such that $\UgraphE(L)$ is a tree. Then either $F=\F_3$ and $\dim L=1$, or $F=\F_2$ and $L$ is one-dimensional or the non-abelian two-dimensional Lie algebra.
\end{proposition}

\begin{proof}
By Theorem \ref{Trees}, either $F=\F_3$ and $\dim L=1$, or $F=\F_2$ and $L$ satisfies (d)(ii); in particular $C_L(u)=\F_2u$ for every $u\in L^*$. Assume $F=\F_2$ and $\dim L\geq 3$, and let $x$ be the unique nonzero ad-nilpotent element. Choose $y,z\in L$ such that $x,y,z$ are linearly independent. Then $y$, $z$ and $y+z$ lie outside $\{0,x\}$, so they are not ad-nilpotent.

\emph{$y$ and $z$ are toral.} We have $[y^{[2]},y]=(\ad y)^2(y)=0$, so $y^{[2]}\in C_L(y)=\F_2y$. If $y^{[2]}=0$, then $(\ad y)^2=\ad y^{[2]}=0$, contradicting $y\notin E(L)$. Hence $y^{[2]}=y$, and likewise $z^{[2]}=z$. Since $\ch(F)=2$, we get
\begin{align*}
[[y,z],y] & =(\ad y)^2(z)=[y^{[2]},z]=[y,z],\\ 
[[y,z],z] & =(\ad z)^2(y)=[z^{[2]},y]=[y,z],
\end{align*}
so $[[y,z],y+z]=0$, that is, $[y,z]\in C_L(y+z)=\F_2(y+z)$. Since $z\notin C_L(y)=\F_2y$, we have $[y,z]\neq 0$; hence $[y,z]=y+z$.

Now $\ad(y+z)(y)=[z,y]=y+z$ and $\ad(y+z)(y+z)=0$, so $(\ad(y+z))^2(y)=0$ and $y+z\to y$. Thus $\{x,y,y+z\}$ is a triangle in $\UgraphE(L)$, a contradiction. Hence $\dim L\leq 2$, and the result follows from Corollary \ref{solvtrees}.
\end{proof}

\subsection{Triangles}

By Lemma \ref{Out}, triangles of $\UgraphE(L)$ arise from lines (when $|F|\geq 4$), from the universal vertices $E(L)\setminus\{0\}$, and from nilpotent subalgebras (Lemma \ref{nilclique}). This motivates the following definition.

\begin{definition}
A triangle of $\UgraphE(L)$ is \emph{genuine} if its three vertices lie outside $E(L)$ and on pairwise distinct lines.
\end{definition}

\begin{proposition}\label{genuine}
Let $F=\F_q$.
\begin{enumerate}
\item If $\UgraphE(L)$ has a genuine triangle, then $\dim L_0(x)\geq 2$ for some $x\in L\setminus E(L)$.
\item If $S$ is a nilpotent subalgebra of $L$ and $S\setminus E(L)$ contains three elements on pairwise distinct lines, then $\UgraphE(L)$ has a genuine triangle.
\item If $\graphE(L)$ has cone-and-lines type $(n,m,k)$ with $m\geq 2$, then the cone $N$ is $E(L)\setminus\{0\}$, and $\UgraphE(L)$ has no genuine triangles.
\end{enumerate}
\end{proposition}

\begin{proof}
(1) Take an edge $x\sim y$ of the triangle. Then $x,y\notin E(L)$ and $y\notin\langle x\rangle$. By Lemma \ref{Out}(1) we may assume $y\in L_0(x)$, so $\langle x,y\rangle\subseteq L_0(x)$.

(2) This follows from Lemma \ref{nilclique}.

(3) By conditions (A) and (B) of Definition \ref{cone-lines}, every element of $N$ is a universal out-vertex. By (D) and $m\geq2$, no element of a line is. Hence $N=E(L)\setminus\{0\}$ by Lemma \ref{Out}(3), and (D) excludes edges between distinct lines.
\end{proof}

\subsection{Planarity}

\begin{proposition}\label{planar}  
Let $L$ be a solvable Lie algebra over $\F_q$. Then $\UgraphE(L)$ is planar if and only if one of the following holds:
\begin{enumerate}
\item[(i)] $\dim L=1$ and $q\in\{2,3,4,5\}$;
\item[(ii)] $L$ is two-dimensional abelian and $q=2$; or
\item[(iii)] $L$ is the two-dimensional non-abelian Lie algebra and $q\in\{2,3\}$.
\end{enumerate}
\end{proposition}

\begin{proof}
Suppose first that $L$ is nilpotent, with $\dim L=n$. Then $\UgraphE(L)\cong K_{q^n-1}$, which is planar if and only if $q^n-1\leq 4$. This happens when $n=1$ and $q\in\{2,3,4,5\}$, or when $n=2$ and $q=2$, giving (i) and (ii).

Suppose now that $L$ is not nilpotent, and let $N=N(L)$, of dimension $m\geq1$. Every nonzero element of $N$ is a universal vertex, and each line outside $N$ is a clique on $q-1$ vertices (Lemma \ref{Out}). So $N\setminus\{0\}$ together with one such line is a clique on $q^m+q-2$ vertices, and planarity forces $q^m+q-2\leq 4$. Hence either $m=2$ and $q=2$, or $m=1$ and $q\in\{2,3\}$.

\emph{Case $m=2$, $q=2$.} Since $L$ is not nilpotent, $\dim L\geq 3$. Let $x,y$ be a basis of $N$ and $z\notin N$. Then $x,y,x+y$ are universal vertices, each adjacent to $z$, $z+x$ and $z+y$. This gives a subgraph isomorphic to $K_{3,3}$, so $\UgraphE(L)$ is not planar.

\emph{Case $m=1$.} By Lemma \ref{selfcent}, $C_L(N)=N$, so $L/N$ embeds in $\mathfrak{gl}(N)\cong\F_q$ and $\dim L\leq 2$. Hence $L$ is the non-abelian two-dimensional algebra, and $\UgraphE(L)\cong K_{q-1}\vee qK_{q-1}$ by Corollary \ref{dim2-structure}. For $q=2$ this is the path $P_3$. For $q=3$ it is $K_2\vee 3K_2$, which is the union of three copies of $K_4$ glued along a common edge, and so is planar (see Figure \ref{fig:dim2}).
\end{proof}

\end{document}